\documentclass[10pt]{amsart}
\usepackage{mathrsfs,amssymb,setspace}
\usepackage{verbatim, dsfont, enumerate, color, stmaryrd, bbold, bm, amsmath,mathabx}
\usepackage[hidelinks]{hyperref}

\theoremstyle{plain}
\newtheorem{theorem}{Theorem}[section]
\newtheorem{lemma}[theorem]{Lemma}
\newtheorem{proposition}[theorem]{Proposition}
\newtheorem{corollary}[theorem]{Corollary}

\theoremstyle{definition}

\theoremstyle{remark}

\usepackage[all]{xy}
\newcommand{\Aut}{\operatorname{Aut}}
\newcommand{\St}{\operatorname{St}}
\newcommand{\Rist}{\operatorname{Rist}}

\newcommand{\Sym}{\operatorname{Sym}}
\newcommand{\wh}{\widehat}

\newcommand{\cref}[1]{Corollary \ref{#1}}

\begin{document}

\title[The Hanoi Towers groups are branch]{The Hanoi Towers groups are branch}
\author[Sagar Saha]{Sagar Saha}
\address{Department of Mathematical Sciences, Indian Institute of Science Education and Research (IISER)
	Mohali, Mohali, India.}
\email{sagarsaha@iisermohali.ac.in}


\begin{abstract}
	For $d\geq3$, let $H_d$ denote the Hanoi Towers group on $d$ pegs. While $H_3$ is a contracting regular branch group, the groups $H_d$ for $d\geq4$ are non-contracting and were known to be weakly branch. In this paper, by studying their rigid stabilizers, we establish that $H_d$ is branch for every $d\geq4$, thereby answering a question of Skipper. Furthermore, we show that the rigid kernel of $H_4$ is a pro-$2$ group.
\end{abstract}


\maketitle

\vspace{.5cm}

\section{Introduction}

The study of groups acting on rooted trees has led to the construction of several examples of infinite groups with interesting algebraic properties. Among these, branch groups form an important class of groups, particularly in the study of just infinite groups and the congruence subgroup problem (see \cite{BGSunic, BSZ, GrigJust}). A number of well-known examples of branch groups arise as self-similar groups acting on regular rooted trees. For an account of self-similar groups and branch groups, we refer to \cite{GSsurvey, Nek}.

An interesting family of self-similar groups arising from the classical Tower of Hanoi puzzle was introduced by Grigorchuk and \v{S}uni\'c \cite{GS06} in 2006. For $d\geq3$, the Hanoi Towers group $H_d$ models the puzzle on $d$ pegs and acts on the $d$-regular rooted tree. The Schreier graph associated with the action of $H_d$ on the $k$-th level of the tree, after removing all loops, coincides with the Hanoi graph corresponding to the puzzle with $d$ pegs and $k$ disks. Various aspects of these graphs have been studied in \cite{DDNising, DDNdim, GS06,GSspect}. We also refer to \cite{Bond} for the study of the word problem in the Hanoi Towers groups.

In \cite{GS06}, Grigorchuk and \v{S}uni\'c established that $H_3$ is a contracting regular branch group over its derived subgroup. The study of the congruence subgroup problem for $H_3$ is of particular interest, since it was the first known example of a branch group with non-trivial rigid kernel. Bartholdi, Siegenthaler and Zalesskii \cite{BSZ} showed that its rigid kernel is isomorphic to the Klein four-group. Subsequently, Skipper \cite{Skipper19} gave a constructive proof of this result.

Several families of self-similar groups have been introduced by generalizing the Hanoi Towers group $H_3$. We refer to \cite{CGN, DR, GSunic, MSS, Skipper20} for some such families. In particular, the groups introduced by Skipper \cite{SkipperTh,Skipper20} are contracting regular branch groups. However, these groups are different from the Hanoi Towers groups $H_d$ arising from the puzzle on $d$ pegs for $d\geq4$.

In contrast to $H_3$, the groups $H_d$ for $d\geq4$ are non-contracting. Although these groups are known to be weakly branch, their branchness was left open. In her thesis, Skipper explicitly posed the following question (see \cite[Question~5.2]{SkipperTh}).

\medskip
\noindent
\textit{Is the Hanoi Towers group $H_d$ a branch group 
	for every $d\geq4$?}
\medskip

Recently, Saha and Krishna \cite{SK24,SK26} studied a family of non-contracting weakly regular branch groups and established their branchness by studying the rigid level stabilizers. Motivated by these results, in the present paper we study the rigid stabilizers of the Hanoi Towers groups and answer the above question affirmatively.

\medskip
\noindent
\textbf{Main Theorem (Theorem~\ref{thm:main}).}
\textit{For every $d\geq3$, the Hanoi Towers group $H_d$ is a branch group. Moreover, the rigid kernel of $H_4$ is a pro-$2$ group.}
\medskip

To establish the main theorem, we first construct certain elements of the first-level rigid stabilizers of $H_d$. By studying the sections of these elements, we show that the subgroup $K_1$ consisting of the sections at the vertex $1$ of the elements of $\Rist_{H_d}(1)$ has finite index in $H_d$. We then establish that the rigid level stabilizers of $H_d$ have finite index in $H_d$ at every level.

The paper is organized as follows. In Section~2, we recall some definitions and establish certain preliminary results. In Section~3, we study the rigid stabilizers of $H_d$ and prove the main theorem.

\section{Preliminaries}

For $d\geq2$, let $X=\{1,\ldots,d\}$. We write $X^*$ for the set of all finite words over $X$, including the empty word $\epsilon$. Let $T$ be the $d$-regular rooted tree whose vertex set is $X^*$, with root $\epsilon$, and where each vertex $u$ is adjacent to the vertices $ui$, $i\in X$. For $u\in X^*$, we denote the length of $u$ by $|u|$. For $k\geq0$, let $X^k$ denote the set of all words of length $k$ over $X$. We denote the $k$th level of $T$ by $\wh{k}$, that is, $\wh{k}=X^k$. For $u\in X^*$, let $T_u$ denote the subtree of $T$ rooted at $u$. Note that $T_u$ is naturally isomorphic
to $T$.

Let $\Aut(T)$ denote the group of all automorphisms of the rooted tree $T$. For $g,h\in\Aut(T)$ and $u\in X^*$, we follow the convention that $gh(u)=h(g(u))$. For $g\in\Aut(T)$ and $u\in X^*$, there exists a unique automorphism $g|_u$ of $T$ such that $g(uv)=g(u)g|_u(v)$ for all $v\in X^*$.
The automorphism $g|_u$ is called the \textit{section} of $g$ at $u$. For $g,h\in\Aut(T)$ and $u,v\in X^*$, we have $(gh)|_u=g|_u h|_{g(u)}$ and $g|_{uv}=(g|_u)|_v$. Let $\Sym(X)$ denote the symmetric group on $X$, with permutations composed according to the above convention. For $g\in\Aut(T)$, let $\lambda_g\in\Sym(X)$ denote the permutation induced by $g$ on the first level of $T$. We write $g=(g|_1,\ldots,g|_d)\lambda_g$.

A subgroup $G$ of $\Aut(T)$ is said to be \textit{self-similar} if $g|_u\in G$ for all $g\in G$ and $u\in X^*$. The group $G$ is said to be \textit{spherically transitive} if it acts transitively on each level of $T$.

For a vertex $u\in X^*$, the \textit{stabilizer} and the \textit{rigid stabilizer} of $u$ in $G$ are defined, respectively, by $\St_G(u)=\{g\in G:g(u)=u\}$ and
$\Rist_G(u)=\{g\in G:g(v)=v\text{ for all } v\in X^*\setminus uX^*\}$. For $k\geq1$, the \textit{stabilizer} and the \textit{rigid stabilizer of the $k$th level} of $T$ are defined, respectively, by $\St_G(\wh{k})=\bigcap_{u\in X^k}\St_G(u)$ and $\Rist_G(\wh{k})=\langle\Rist_G(u):u\in X^k\rangle$. Note that $\Rist_G(\wh{k})=\prod_{u\in X^k}\Rist_G(u)$ is a direct product, $\Rist_G(\wh{k})\leq\St_G(\wh{k})$, and $\St_G(\wh{k})$ has finite index in $G$.

Let $G$ be self-similar. For $u\in X^*$, the map $\pi_u:\St_G(u)\longrightarrow G$, defined by $\pi_u(g)=g|_u$, is a homomorphism, and its restriction
to $\Rist_G(u)$ is injective. The group $G$ is said to be \textit{fractal} if $\pi_u(\St_G(u))=G$ for every $u\in X^*$.

For $k\geq1$, let $\psi_k:\St_G(\wh{k})\longrightarrow G^{d^k}$ be the homomorphism defined by $\psi_k(g)=(g|_u)_{u\in X^k}$, where the vertices
of $X^k$ are taken in lexicographic order. Note that $\psi_k$ is injective.

Throughout the paper, $e$ denotes the identity element. A spherically transitive subgroup $G$ of $\Aut(T)$ is said to be \textit{branch} if $[G:\Rist_G(\wh{k})]<\infty$ for every $k\geq1$, and is said to be \textit{weakly branch} if $\Rist_G(\wh{k})\neq\{e\}$ for every $k\geq1$.

A spherically transitive self-similar group $G$ is said to be \textit{regular branch} over a normal subgroup $K$ of finite index in $G$ if
$K^d\leq\psi_1(K\cap\St_G(\wh{1}))$.

A self-similar group $G$ is said to be \textit{contracting} if there exists a finite subset $\mathcal{N}$ of $G$ such that for every $g\in G$, there exists a positive integer $n$ such that $g|_u\in\mathcal{N}$ whenever $|u|\geq n$; otherwise it is said to be \textit{non-contracting}.

For a branch group $G$, the branch completion and the congruence completion of $G$ are given, respectively, by $\widetilde{G}=\varprojlim_{k\geq1}G/\Rist_G(\wh{k})$ and $\overline{G}=\varprojlim_{k\geq1}G/\St_G(\wh{k})$. The kernel of the natural epimorphism
$\widetilde{G}\longrightarrow\overline{G}$ is called the \textit{rigid kernel} of $G$. It is isomorphic to $\varprojlim_{k\geq1}\St_G(\wh{k})/\Rist_G(\wh{k})$,
where the maps are induced by the inclusions of level stabilizers (see \cite{BSZ}).

For elements $g,h$ of a group, we write $g^h=h^{-1}gh$ and $[g,h]=g^{-1}h^{-1}gh$. For $m\geq3$, we write $[g_1,\ldots,g_m]=[[g_1,\ldots,g_{m-1}],g_m]$, with the convention that $[g_1]=g_1$. For a group $G$, we denote its derived subgroup by $G'$
and the $j$th term of its lower central series by $\gamma_j(G)$, where $\gamma_1(G)=G$ and $\gamma_{j+1}(G)=[\gamma_j(G),G]$ for every $j\geq1$.

We shall use the following elementary result concerning the lower central series of a group.

\begin{lemma}\label{lem:comm-power}
	Let $G$ be a group and let $q,j$ be positive integers. Let $f_i,g_i\in G$ be such that $g_i\equiv f_i^q\pmod{G'}$ for all $1\leq i\leq j$.
	Then
	\[[g_1,\ldots,g_j]\equiv[f_1,\ldots,f_j]^{q^j}\pmod{\gamma_{j+1}(G)}.\]
\end{lemma}

\begin{proof}
	We proceed by induction on $j$. For $j=1$, the assertion follows from the hypothesis. Let $j\geq2$. Since $[\gamma_j(G),G]=\gamma_{j+1}(G)$,
	for $u,v\in\gamma_{j-1}(G)$ and $h,k\in G$, we have
	\[
	\begin{aligned}
		[uv,h]&=[u,h]^v[v,h]\equiv[u,h][v,h],\\
		[u,hk]&=[u,k][u,h]^k\equiv[u,h][u,k]
	\end{aligned}
	\]
	modulo $\gamma_{j+1}(G)$. In particular, $[u,h^{-1}]\equiv[u,h]^{-1} \pmod{\gamma_{j+1}(G)}$ and hence $[u,[h,k]]\equiv e \pmod{\gamma_{j+1}(G)}$. Thus $[\gamma_{j-1}(G),G']\leq\gamma_{j+1}(G)$. Further, by repeated application of the above congruences, we have $[u^s,h^t]\equiv[u,h]^{st}\pmod{\gamma_{j+1}(G)}$ for all positive integers $s,t$.
	
	By the induction hypothesis,
	$[g_1,\ldots,g_{j-1}]\equiv [f_1,\ldots,f_{j-1}]^{q^{j-1}}\pmod{\gamma_j(G)}$. Since $g_j\equiv f_j^q\pmod{G'}$, $[\gamma_j(G),G]=\gamma_{j+1}(G)$ and $[\gamma_{j-1}(G),G']\leq\gamma_{j+1}(G)$, we obtain
	\[
	\begin{aligned}
		[g_1,\ldots,g_j]
		&\equiv [[f_1,\ldots,f_{j-1}]^{q^{j-1}},f_j^q]\\
		&\equiv [f_1,\ldots,f_j]^{q^j}
		\pmod{\gamma_{j+1}(G)}.
	\end{aligned}
	\]
	This completes the induction.
\end{proof}

We now recall the definition of the Hanoi Towers groups. Let $d\geq3$. For $1\leq i<j\leq d$ and $l \in X$, let $a_{ij}\in\Aut(T)$ be
defined recursively by
\begin{equation*}\label{eq:rec}
	\lambda_{a_{ij}}=(i\;j),\qquad
	a_{ij}|_l=
	\begin{cases}
		e, & l\in\{i,j\},\\
		a_{ij}, & l\notin\{i,j\}.
	\end{cases}
\end{equation*}
The Hanoi Towers group $H_d$ on $d$ pegs is the group generated by $A=\{a_{ij}:1\leq i<j\leq d\}$. We adopt the convention that $a_{ji}=a_{ij}$ whenever $i<j$.

It follows from the definition of the generators that $H_d$ is self-similar. Note that $a_{ij}^2=e$ for every $a_{ij}\in A$. Further, $[a_{ij},a_{kl}]=e$ whenever $i,j,k,l\in X$ are pairwise distinct, since $a_{ij}$ and $a_{kl}$ interchange letters from disjoint subsets of $X$. Since $H_d$ is generated by $\binom{d}{2}$ elements of order two, $H_d/H_d'$ is an elementary abelian $2$-group of order dividing $2^{\binom{d}{2}}$. In particular, $H_d'$ has finite index in $H_d$, and hence is finitely generated.

Note that every permutation $\sigma\in\Sym(X)$ induces an automorphism of $H_d$ given on the generators by $a_{ij}\longmapsto a_{\sigma(i)\sigma(j)}$. Indeed, this automorphism is induced by conjugation by the automorphism of $T$ which applies $\sigma$ to each letter of a word in $X^*$. For $u\in X^*$, $g\in\St_{H_d}(u)$ and $h\in H_d$, we have$(g^h)|_{h(u)}=(g|_u)^{h|_u}$.

The following lemma will be used in the subsequent section.

\begin{lemma}\label{lem:move}
	For every $i\in X$, $f\in H_d$ and $\sigma\in\Sym(X)$, there exists $g\in H_d$ such that $g|_i=f$ and $\lambda_g=\sigma$.
\end{lemma}

\begin{proof}
	Let $p,q\in X\setminus\{i\}$ be distinct. By the definition of the generators, we have $(a_{ip}a_{pq}a_{qi})|_i=e$ and $\lambda_{a_{ip}a_{pq}a_{qi}}=(p\;q)$. Since the transpositions $(p\;q)$, where $p,q\in X\setminus\{i\}$, generate the stabilizer of $i$ in $\Sym(X)$, for every permutation $\tau\in\Sym(X)$ fixing $i$, there exists $h\in H_d$ such that $h|_i=e$ and $\lambda_h=\tau$.
	
	Now let $\sigma\in\Sym(X)$ with $\sigma(i)=j\neq i$. Since $\sigma(i\;j)$ fixes $i$, there exists $h\in H_d$ such that $h|_i=e$ and $\lambda_h=\sigma(i\;j)$. Note that $(ha_{ij})|_i=e$ and $\lambda_{ha_{ij}}=\sigma$. Thus, for every $\sigma\in\Sym(X)$, there exists $h\in H_d$ such that $h|_i=e$ and $\lambda_h=\sigma$.
	
	Let $a_{pq}\in A$. If $i\notin\{p,q\}$, then $a_{pq}\in\St_{H_d}(i)$ and $a_{pq}|_i=a_{pq}$. If $i\in\{p,q\}$, choose $k\in X\setminus\{p,q\}$.
	Then $a_{pq}^{a_{ki}}\in\St_{H_d}(i)$ and $(a_{pq}^{a_{ki}})|_i=a_{pq}$. Thus $A\subseteq\pi_i(\St_{H_d}(i))$ and hence $\pi_i(\St_{H_d}(i))=H_d$.
	
	Let $h_1\in\St_{H_d}(i)$ be such that $h_1|_i=f$. By the preceding argument, there exists $h_2\in H_d$ such that $h_2|_i=e$ and $\lambda_{h_2}=\lambda_{h_1}^{-1}\sigma$. Put $g=h_1h_2$. Since $h_1(i)=i$, we have $g|_i=f$ and $\lambda_g=\sigma$.
\end{proof}

\begin{corollary}\label{cor:fractal}
	The group $H_d$ is fractal and spherically transitive. Moreover, $\pi_i(\St_{H_d}(\wh{1}))=H_d$ for every $i\in X$.
\end{corollary}

\begin{proof}
	By Lemma~\ref{lem:move}, taking $\sigma$ to be the identity permutation, we have $\pi_i(\St_{H_d}(\wh{1}))$  $= H_d$ for every $i\in X$. In particular, $\pi_i(\St_{H_d}(i))=H_d$. By induction on the length of $u$, it follows that $\pi_u(\St_{H_d}(u))=H_d$ for every $u\in X^*$. Thus $H_d$ is fractal. Since the permutations induced by the generators of $H_d$ on the first level generate $\Sym(X)$, the group $H_d$ acts transitively on the first level of $T$. Hence $H_d$ is spherically transitive.
\end{proof}

\section{Branchness of the Hanoi Towers groups}
Put $K_1=\{g|_1:g\in\Rist_{H_d}(1)\}$. By conjugating elements of $\Rist_{H_d}(1)$ by $a_{1i}$ for $i\ne1$, we get $\pi_i(\Rist_{H_d}(i))=K_1$ for all $i\in X$. Observe that, $K_1\trianglelefteq H_d$. Also, every permutation of $X$ induces an automorphism of $H_d$ preserving $K_1$.

Put $h=a_{23}a_{12}a_{13}a_{12}$, $x=[a_{23},a_{13}]$ and $u=h^2$. By a direct calculation, we have $h=(a_{23}a_{13},a_{12},a_{12},h,\ldots,h)$. Hence
\begin{equation}\label{eq:u}
	u=(x,e,e,u,\ldots,u).
\end{equation}
Since $H_d/H_d'$ has exponent two, $u\in H_d'$.  Consequently, $u|_i\in H_d'$ for all $i\in X$.

\begin{lemma}\label{lem:prescribe}
	Let $i,j,k$ be distinct letters in $X$. For every $f\in H_d'$, there exists $g\in\St_{H_d}(\wh1)$ such that $g|_i=f$, $g|_j=g|_k=e$, and $g|_l\in H_d'$ for every $l\in X$.
\end{lemma}
\begin{proof}
	Let $r,s,t\in X$ be pairwise distinct and let $v\in H_d$. Put $u_0=(a_{st}a_{rs}a_{rt}a_{rs})^2$. By Equation~\eqref{eq:u}, we have $u_0|_r=[a_{st},a_{rt}]$, $u_0|_s=u_0|_t=e$, and $u_0|_l=u_0$ for $l\notin\{r,s,t\}$. By Lemma~\ref{lem:move}, there exists $b_0\in H_d$ such that $b_0(r)=i, b_0(s)=j, b_0(t)=k$ and $b_0|_r=v$. Note that $u_0^{b_0}\in\St_{H_d}(\wh1)$ and 
	\[
	(u_0^{b_0})|_i=[a_{st},a_{rt}]^v,\qquad (u_0^{b_0})|_j=(u_0^{b_0})|_k=e.
	\]
	Here all sections of $u_0^{b_0}$ belong to $H_d'$. Now
	\[
	H_d'=\langle [a_{st},a_{rt}]^v:\ r,s,t\in X\text{ pairwise distinct},\ v\in H_d\rangle,
	\]
	as $[a_{ij},a_{kl}]=e$ for pairwise distinct $i,j,k,l$. Since the elements $u_0^{b_0}$ fix the first level, their products and inverses are computed sectionwise. The result follows.
\end{proof}

Put $m=\lceil(d-1)/2\rceil$. The following lemma shows that $\gamma_m(H_d')$ is contained in $K_1$.
\begin{lemma}\label{lem:deep}
	For every $f\in\gamma_m(H_d')$ and every $i\in X$, there exists an element of $\Rist_{H_d}(i)$ whose section at $i$ is $f$. In particular, $\gamma_m(H_d')\leq K_1$.
\end{lemma}
\begin{proof}
	Choose two-element subsets $Y_1,\ldots,Y_m$ of $X\setminus\{i\}$ such that $\bigcup_{j=1}^mY_j=X\setminus\{i\}$. Let $f_1,\ldots,f_m\in H_d'$. By Lemma~\ref{lem:prescribe}, for each $j$ there exists $g_j\in\St_{H_d}(\wh1)$ such that $g_j|_i=f_j$ and $g_j|_l=e$ for $l\in Y_j$. Since the elements $g_j$ fix the first level, the section of their commutator at $l$ is the commutator of their sections at $l$. For $l\ne i$, at least one of these sections is trivial. Therefore,
	\[
	[g_1,\ldots,g_m]|_l=
	\begin{cases}
		[f_1,\ldots,f_m],&l=i,\\
		e,&l\ne i.
	\end{cases}
	\]
	Since $\gamma_m(H_d')$ is generated by the elements $[f_1,\ldots,f_m]$ with $f_j\in H_d'$, the result follows.
\end{proof}

In particular, $H_d'\leq K_1$ for $d=3$ and $H_d''\leq K_1$ for $d=4,5$. For the next lemmas, assume that $d\geq4$.

\begin{lemma}\label{lem:fourword}
	Let $\xi=a_{34}a_{23}a_{24}a_{12}a_{23}a_{13}$ and
	$\zeta=(a_{12}a_{23}a_{13}a_{23})^2$.
	Put $\eta=[(\zeta^{a_{34}})^{-1},\xi]$ and $\omega=u\eta$.
	Then
	\[
	\eta=(e,e,e,u^{-1}x,\eta,\ldots,\eta)
	\quad\text{and}\quad
	\omega=(x,e,e,x,\omega,\ldots,\omega).
	\]
	Further, $\omega^{a_{14}}=\omega$.
\end{lemma}
\begin{proof}
	By a direct calculation, we have
	\begin{align*}
		a_{34}a_{23}a_{24} &= (a_{34}a_{23}a_{24},a_{34}a_{24},a_{23},e,\ldots)(2\;3),\\
		a_{12}a_{23}a_{13} &= (e,a_{23},a_{12}a_{13},a_{12}a_{23}a_{13},\ldots)(2\;3),
	\end{align*}
	where in each tuple the sections at $i\geq5$ are equal to the element on the left. In particular, $\xi$ fixes the first level, and multiplying the two recursions gives
	\[
	\xi=(a_{34}a_{23}a_{24},a_{34}a_{24}a_{12}a_{13},e, a_{12}a_{23}a_{13},\xi,\ldots,\xi).
	\]
	Put $z=[a_{12},a_{13}]$. By Equation~\eqref{eq:u}, with the indices $1$ and $3$ interchanged,
	\[
	\zeta=(e,e,z,\zeta,\ldots,\zeta),\qquad \zeta^{a_{34}}=(e,e,\zeta,z,\zeta^{a_{34}},\ldots,\zeta^{a_{34}}).
	\]
	Since $\xi$ and $\zeta^{a_{34}}$ fix the first level, the above recursions give
	\[
	\eta=(e,e,e,[z^{-1},a_{12}a_{23}a_{13}],\eta,\ldots,\eta).
	\]
	As $z^{a_{12}}=z^{-1}$, we have $\eta|_4 = z z^{a_{23}a_{13}}$. Also, $a_{12}a_{13}a_{12}=a_{13}z^{-1}$. Hence by the definition of $u$,
	\begin{equation}\label{eq:ufactor}
			u=(a_{23}a_{13}z^{-1})^2
			=(a_{23}a_{13})^2(z^{a_{23}a_{13}})^{-1}z^{-1}
			=x(zz^{a_{23}a_{13}})^{-1}.
	\end{equation}
	It follows that $\eta|_4=u^{-1}x$. Multiplying $u$ and $\eta$ gives the stated recursion for $\omega$. Further, $\omega^{a_{14}}=(x,e,e,x,\omega^{a_{14}},\ldots,\omega^{a_{14}})$. Thus $\omega^{a_{14}}$ and $\omega$ agree on every level, by induction on the level. Therefore $\omega^{a_{14}}=\omega$.
\end{proof}

Let $L$ be the set of all $f\in H_d'$ for which there exists $b_0\in\St_{H_d}(\wh1)$ satisfying
\begin{equation}\label{eq:L}
	b_0|_1\equiv f\pmod{H_d''},\qquad b_0|_i\in H_d'' \qquad\text{for } i\ne1.
\end{equation}
Taking products and inverses of the elements in Equation~\eqref{eq:L}, we see that $L$ is a subgroup of $H_d'$ containing $H_d''$. By Lemma~\ref{lem:move}, $L\trianglelefteq H_d$. Conjugation by $a_{1i}$ for $i\ne1$ shows that the definition of $L$ is unchanged if $1$ is replaced by any $i\in X$. Also, $L$ is invariant under the automorphisms of $H_d$ induced by permutations of $X$. In particular, $H_d'/L$ is abelian.

We next establish some properties of $L$ which will be used to show that $K_1$ has finite index in $H_d$.
\begin{lemma}\label{lem:cancel}
	Let $g\in\St_{H_d}(\wh1)$ such that $g|_j\in H_d'$ for all $j\in X$. If $g|_j\in L$ for all $j\ne i$, then $g|_i\in L$.
\end{lemma}
\begin{proof}
	For each $j\ne i$, by the definition of $L$, there exists $g_j\in\St_{H_d}(\wh1)$ such that $g_j|_j\equiv g|_j\pmod{H_d''}$ and $g_j|_l\in H_d''$ for $l\ne j$. Let $\xi=g\prod_{j\ne i}g_j^{-1}$, where the factors are taken in increasing order of $j$. Observe that, $\xi|_i\equiv g|_i\pmod{H_d''}$ and $\xi|_l\in H_d''$ for $l\ne i$. Hence $g|_i\in L$ by the definition of $L$.
\end{proof}

\begin{lemma}\label{lem:sign}
	Let $r,s,t\in X$ be pairwise distinct and put $y=[a_{rt},a_{st}]$. For every $a_{ij}\in A$, we have
	\[
	y^{a_{ij}}\equiv
	\begin{cases}
		y^{-1},&t\in\{i,j\},\\
		y,&t\notin\{i,j\}
	\end{cases}\pmod L.
	\]
	Further, $u\equiv x\pmod L$.
\end{lemma}
\begin{proof}
	Since $L$ is invariant under the automorphisms of $H_d$ induced by permutations of $X$, it suffices to establish the first assertion for $x=[a_{23},a_{13}]$. Throughout the proof, congruences are taken modulo $L$, unless otherwise stated.
	
	Let $f\in H_d'$. By Equation~\eqref{eq:u}, we have
	\[
	h^{a_{12}}=(a_{12},a_{23}a_{13},a_{12},h^{a_{12}},\ldots,h^{a_{12}}).
	\]
	Put $g=h(h^{a_{12}})^{-1} \in H_d'$. Then
	\[
	g=(a_{23}a_{13}a_{12},a_{12}a_{13}a_{23},e,g,\ldots,g).
	\]
	By Lemma~\ref{lem:prescribe}, there exists $\xi_0\in\St_{H_d}(\wh1)$ such that $\xi_0|_1=f$, $\xi_0|_2=\xi_0|_3=e$ and $\xi_0|_j\in H_d'$ for all $j\in X$. Thus $[\xi_0,g]$ has section $[f,a_{23}a_{13}a_{12}]$ at $1$, trivial sections at $2,3$, and sections in $H_d''$ elsewhere. By the definition of $L$,
	\[
	[f,a_{23}a_{13}a_{12}]\in L.
	\]
	Applying permutations of $X$ gives
	\begin{equation}\label{eq:triangle}
		[f,a_{ij}a_{jk}a_{ki}]\in L
	\end{equation}
	where $f\in H_d'$ and $i,j,k\in X$ are pairwise distinct. In particular, $f^{a_{23}a_{13}a_{12}}\equiv f$. Conjugating this congruence by $a_{12}$, which is an involution, gives
	\begin{equation*}
		f^{a_{23}a_{13}}\equiv f^{a_{12}}\qquad \text{for all } f\in H_d'.
	\end{equation*}
	As $x^{a_{23}}=x^{a_{13}}=x^{-1}$, we have $x^{a_{12}}\equiv x$. Similarly, for $z=[a_{12},a_{13}]$, we have $z^{a_{23}a_{13}}\equiv z^{a_{12}}=z^{-1}$. Substituting this into Equation~\eqref{eq:ufactor}, we obtain
	\[
	u\equiv x(zz^{-1})^{-1}=x.
	\]
	
	Let $\xi,\zeta,\eta,\omega$ be the elements of Lemma~\ref{lem:fourword}. Since
	\[
	\xi=(a_{34}a_{23}a_{24})(a_{12}a_{23}a_{13}),
	\]
	Equation~\eqref{eq:triangle} implies that $f^\xi\equiv f$ for all $f\in H_d'$. As $\zeta\in H_d'$, we get $\eta=[(\zeta^{a_{34}})^{-1},\xi]\in L$. Thus $\omega=u\eta\equiv u\equiv x$. Since $\omega^{a_{14}}=\omega$ and $L\trianglelefteq H_d$, it follows that $x^{a_{14}}\equiv x$.
	
	By interchanging $4$ and $j$, we get $x^{a_{1j}}\equiv x$ for every $j\geq4$. By interchanging $1$ and $2$, we obtain
	$(x^{-1})^{a_{2j}}\equiv x^{-1}$, and hence
	$x^{a_{2j}}\equiv x\pmod L$. By Equation~\eqref{eq:triangle}, $[x,a_{13}a_{1j}a_{3j}]\in L$, so that
	\[
	x^{a_{3j}}\equiv x^{a_{13}a_{1j}}\equiv (x^{-1})^{a_{1j}}\equiv x^{-1}
	\qquad \text{for all }j\geq4.
	\]
	If $i,j\notin\{1,2,3\}$, then $a_{ij}$ commutes with both $a_{23}$ and $a_{13}$, and hence $x^{a_{ij}}=x$. This proves the assertion for $x$ and by permuting the indices, for every $[a_{rt},a_{st}]$.
\end{proof}

\begin{lemma}\label{lem:powers}
	For every $f\in H_d'$, $f^{d-2}\in L$.
\end{lemma}
\begin{proof}
	By Equation~\eqref{eq:u} and Lemma~\ref{lem:sign}, we have $u|_2=u|_3=e$ and $u|_l\equiv x\pmod L$ for $l\notin\{2,3\}$. For $j\in X\setminus\{2,3\}$, put $u_j=u^{a_{2j}}$. Since $a_{2j}$ interchanges $2$ and $j$ and $x^{a_{2j}}\equiv x\pmod L$, we have
	\[
	u_j|_l\equiv
	\begin{cases}
		e,&l\in\{j,3\},\\
		x,&l\notin\{j,3\}
	\end{cases}\pmod L.
	\]
	Consider the element
	\[
	\xi=\left(\prod_{j\in X\setminus\{2,3\}}u_j\right)u^{-(d-3)},
	\]
	where the factors are taken in increasing order of $j$. Since all these factors fix the first level, for every $j\in X\setminus\{2,3\}$, we have $u_j|_2\equiv x\pmod L$ and $u_j|_3\equiv e\pmod L$. Further, for $l\in X\setminus\{2,3\}$, we have $u_l|_l\equiv e\pmod L$ and $u_j|_l\equiv x\pmod L$ for every $j\in X\setminus\{2,3,l\}$. Since $u|_2=u|_3=e$ and $u|_l\equiv x\pmod L$ for every $l\in X\setminus\{2,3\}$, we obtain
	\[
	\xi|_l\equiv
	\begin{cases}
		x^{d-2},&l=2,\\
		e,&l=3,\\
		x^{d-3}x^{-(d-3)}=e,&l\notin\{2,3\}
	\end{cases}\pmod L.
	\]
	Since $u|_l\in H_d'$ for every $l\in X$ and $H_d'\trianglelefteq H_d$, we have $\xi|_l\in H_d'$ for every $l\in X$. By Lemma~\ref{lem:cancel}, $\xi|_2\in L$ and hence $x^{d-2}\in L$.
	
	Since $L$ is invariant under permutations of $X$, it follows that $[a_{rt},a_{st}]^{d-2}\in L$ for pairwise distinct $r,s,t\in X$. Also, by Lemma~\ref{lem:sign}, for every $v\in H_d$, the element $[a_{rt},a_{st}]^v$ is congruent modulo $L$ to $[a_{rt},a_{st}]$ or its inverse, by applying the lemma successively to the generators in a word representing $v$. Since $H_d'$ is generated by these conjugates and $H_d'/L$ is abelian, $f^{d-2}\in L$ for all $f\in H_d'$.
\end{proof}

Put $q=d-2$. We next use Lemmas~\ref{lem:deep} and \ref{lem:powers} to construct elements of $\Rist_{H_d}(1)$.

\begin{lemma}\label{prop:actual}
	For $m=\lceil(d-1)/2\rceil$, define positive integers $N_m,\ldots,N_1$ by
	\[
	N_m=1,\qquad N_j=q^jN_{j+1}^{\,2}\quad \text{for } 1\leq j<m.
	\]
	Then for every $f\in\gamma_j(H_d')$, the element $(f^{N_j},e,\ldots,e)$ belongs to $H_d$. In particular, $f^{N_j}\in K_1$.
\end{lemma}
\begin{proof}
	We proceed by descending induction on $j$. The assertion for $j=m$ follows from Lemma~\ref{lem:deep}. Suppose it holds for $j+1$ and put $N=N_{j+1}$.
	Let $f_1,\ldots,f_j\in H_d'$. By Lemma~\ref{lem:powers} and the definition of $L$, choose $b_1,\ldots,b_j\in\St_{H_d}(\wh1)$ such that $b_i|_1\equiv f_i^q\pmod{H_d''}$ and $b_i|_l\in H_d''$ for $l\ne1$. Set $\xi=[b_1,\ldots,b_j]$, where $\xi=b_1$ if $j=1$. Since $b_i|_1\equiv f_i^q\pmod{H_d''}$ for all $1\leq i\leq j$, by Lemma~\ref{lem:comm-power}, applied to $H_d'$, we have 
	\[\xi|_1\equiv[f_1,\ldots,f_j]^{q^j} \pmod{\gamma_{j+1}(H_d')}.\]
	For $l\neq1$, since $b_1|_l\in H_d''=\gamma_2(H_d')$ and $b_i|_l\in H_d'$ for all $2\leq i\leq j$, it follows that $\xi|_l\in\gamma_{j+1}(H_d')$. Thus
	\begin{equation}\label{eq:weight}
		\xi|_1\equiv[f_1,\ldots,f_j]^{q^j} \pmod{\gamma_{j+1}(H_d')},\qquad \xi|_l\in\gamma_{j+1}(H_d')\qquad \text{for }l\neq1.
	\end{equation}
	
	The commutators $[f_1,\ldots,f_j]$ generate $\gamma_j(H_d')$, and $\gamma_j(H_d')/\gamma_{j+1}(H_d')$ is abelian. Thus multiplying the elements in Equation~\eqref{eq:weight} and their inverses, for every $f\in\gamma_j(H_d')$ we obtain an element
	\[
	\xi_f=(h_1,h_2,\ldots,h_d),
	\]
	where $h_1\equiv f^{q^j}\pmod{\gamma_{j+1}(H_d')}$ and $h_i\in\gamma_{j+1}(H_d')$ for $i\ne1$.
	
	By induction hypothesis, $h_i^N\in K_1$ for $i\ne1$. Hence for each $i\ne1$ there is $\eta_i\in\Rist_{H_d}(i)$ with $\eta_i|_i=h_i^{-N}$. Multiplying these elements gives
	\[
	\xi_f^N \eta_2\cdots \eta_d=(h_1^N,e,\ldots,e).
	\]
	In particular $h_1^N\in K_1$. Since $h_1^N\equiv f^{q^jN}\pmod{\gamma_{j+1}(H_d')}$, write $f^{q^jN}=h_1^N t$ with $t\in\gamma_{j+1}(H_d')$. By induction hypothesis, $t^N\in K_1$. As $K_1$ is normal in $H_d$, we get
	\[
	f^{q^jN^2}=(h_1^Nt)^N\equiv t^N\equiv e\pmod{K_1}.
	\]
\end{proof}

The preceding lemmas allow us to establish the following result.
\begin{proposition}\label{prop:index}
	For every $d\geq3$, the index $[H_d:K_1]$ is finite. Further, for $d=4,5$,
	\[
	[H_d:K_1]\mid 2^{\binom d2}(d-2)^{3\binom d3}.
	\]
	For $d=4$, we have $[H_d',H_d]\leq K_1$.
\end{proposition}

\begin{proof}
	For $d=3$, Lemma~\ref{lem:deep} gives $H_d'\leq K_1$ and the assertion follows from finiteness of $H_d/H_d'$. Assume $d\geq4$.
	
	Fix an ordering $p_1,\ldots,p_n$ of the generating
	set $A$ of $H_d$, where $n=\binom{d}{2}$. As $H_d/H_d'$ is elementary abelian, each coset of $H_d'$ in $H_d$ has a representative of the form
	\[
	p_1^{\epsilon_1}\cdots p_n^{\epsilon_n},\qquad \epsilon_i\in\{0,1\}.
	\]
	Since $H_d'$ is finitely generated, write $H_d'=\langle y_1,\ldots,y_s\rangle$. For $1\leq r<m$, let
	\[
	\mathcal C_r=\{[y_{i_1},\ldots,y_{i_r}]:
	1\leq i_1,\ldots,i_r\leq s\},
	\]
	where $\mathcal C_1=\{y_1,\ldots,y_s\}$. Using the fact that $\gamma_{r+1}(H_d')=[\gamma_{r}(H_d'),H_d']$, one can easily see by induction that
	$\gamma_r(H_d')/\gamma_{r+1}(H_d')$ is generated by the elements of $\mathcal C_r$ modulo $\gamma_{r+1}(H_d')$.
	
	Fix an order on each $\mathcal C_r$. Every element of $H_d'$ is a product of ordered powers of the elements in $\mathcal C_1$, followed by an element of $\gamma_2(H_d')$. Applying the same argument successively to this remaining element, we obtain a product of ordered powers from $\mathcal C_1,\ldots,\mathcal C_{m-1}$ followed by an element of $\gamma_m(H_d')$. The last factor lies in $K_1$. By Lemma~\ref{prop:actual}, $c^{N_r}\in K_1$ for $c\in\mathcal C_r$. Thus every coset of $K_1$ in $H_d$ has a representative of the form
	\begin{equation}\label{eq:reps}
		p_1^{\epsilon_1}\cdots p_n^{\epsilon_n}
		\prod_{r=1}^{m-1}\left(\prod_{c\in\mathcal C_r}c^{e_c}\right),
	\end{equation}
	where $\epsilon_i\in\{0,1\}$ and $0\leq e_c<N_r$ for $c\in\mathcal C_r$. Consequently,
	\[
	[H_d:K_1]\leq 2^n\prod_{r=1}^{m-1}N_r^{s^r}<\infty.
	\]
	
	Now let $d=4,5$. By Lemma~\ref{lem:deep}, $H_d''\leq K_1$. We claim that $L=H_d'\cap K_1$. If $f\in L$, choose $b_0$ as in Equation~\eqref{eq:L}. Since $H_d''\leq K_1$, multiplying $b_0$ by elements of $\Rist_{H_d}(i)$ for $i\ne1$ with sections $(b_0|_i)^{-1}$ at $i$ gives $(b_0|_1,e,\ldots,e)\in H_d$. Hence $b_0|_1\in K_1$, so $f\in K_1$. The reverse inclusion follows from Equation~\eqref{eq:L}.
	
	Since $H_d''\leq K_1$, the quotient $H_d'/(H_d'\cap K_1)$ is abelian. By Lemma~\ref{lem:sign}, conjugation by any generator either fixes or inverts each commutator $[p_i,p_j]$ modulo $K_1$. Since $H_d'$ is generated by the conjugates of these commutators, their images generate $H_d'/(H_d'\cap K_1)$. Further, by Lemma~\ref{lem:powers}, we have $[p_i,p_j]^{d-2}\in K_1$. Hence every coset of $H_d'\cap K_1$ in $H_d'$ has a
	representative of the form
	\[
	\prod_{\substack{i<j\\{}[p_i,p_j]\ne e}} [p_i,p_j]^{r_{ij}}, \qquad 0\leq r_{ij}<d-2.
	\]
	Note that two distinct generators commute if their indices have no letter in common. For every three distinct letters $i,j,k\in X$, the generators
	$a_{ij},a_{ik},a_{jk}$ give precisely three unordered pairs of generators whose indices have exactly one letter in common. Hence there are $3\binom d3$ such pairs.
	
	Since $H_d'/(H_d'\cap K_1)$ is an abelian group generated by at most $3\binom d3$ elements, each of order dividing $d-2$, it is a homomorphic image of a direct product of $3\binom d3$ cyclic groups of order $d-2$. Hence its order divides $(d-2)^{3\binom d3}$. Since $H_d/H_d'$ is an elementary abelian $2$-group generated by at most $\binom d2$ elements and $H_d'\leq H_d'K_1$, the index $[H_d:H_d'K_1]$ divides $2^{\binom d2}$. As $[H_d:K_1]=[H_d:H_d'K_1][H_d':H_d'\cap K_1]$, it follows that
	\[
	[H_d:K_1]\mid 2^{\binom d2}(d-2)^{3\binom d3}.
	\]
	
	Now suppose that $d=4$. By Lemma~\ref{lem:powers}, $[p_i,p_j]^2\in K_1$ and hence $[p_i,p_j]^{-1}\equiv[p_i,p_j]\pmod{K_1}$. Thus, by Lemma~\ref{lem:sign}, we obtain $[p_i,p_j]^{p_k}\equiv[p_i,p_j]\pmod{K_1}$ for all $p_i,p_j,p_k\in A$. Since $H_4=\langle A\rangle$, it follows that
	$[[p_i,p_j],g]\in K_1$ for every $g\in H_4$. As every element of $H_4'$ is a product of powers of the commutators $[p_i,p_j]$ modulo $K_1$, we have
	$[f,g]\in K_1$ for all $f\in H_4'$ and $g\in H_4$. Hence $[H_4',H_4]\leq K_1$.
\end{proof}

We are now in a position to prove the main theorem of this paper.
\begin{theorem}\label{thm:main}
	The Hanoi Towers group $H_d$ is branch for every $d\geq3$. In particular, $H_d$ is a non-contracting branch group for $d\geq4$. Moreover, the rigid kernel of $H_4$ is pro-$2$.
\end{theorem}
\begin{proof}
	By Corollary~\ref{cor:fractal}, $H_d$ is fractal and spherically transitive. For $k\geq1$, put
	\[
	K_k=\{g|_{1^k}:g\in\Rist_{H_d}(1^k)\}.
	\]
	Since $\Rist_{H_d}(1^k)\trianglelefteq\St_{H_d}(1^k)$ and $\pi_{1^k}(\St_{H_d}(1^k))=H_d$, we have $K_k\trianglelefteq H_d$. Further, for every $v\in X^k$, since $H_d$ is spherically transitive, there exists $h\in H_d$ such that $h(1^k)=v$. Since $\Rist_{H_d}(v)=\Rist_{H_d}(1^k)^h$, we have $\pi_v(\Rist_{H_d}(v)) =K_k^{h|_{1^k}}=K_k$. The last equality follows from the normality of $K_k$ in $H_d$.
	
	We now show by induction on $k$ that
	\begin{equation}\label{eq:levelindex}
		[H_d:K_k]\mid[H_d:K_1]^k.
	\end{equation}
	Clearly, the assertion holds for $k=1$. Suppose that it holds for some $k\geq1$. Note that an element $g\in\Rist_{H_d}(1^k)$ belongs to $\Rist_{H_d}(1^{k+1})$ if and only if $g|_{1^k}\in\Rist_{H_d}(1)$. Thus $K_{k+1}=\pi_1(K_k\cap\Rist_{H_d}(1))$. Since $\pi_1:\Rist_{H_d}(1)\to K_1$ is an isomorphism and $K_k\trianglelefteq H_d$, we have
	\[
	\begin{aligned}
		[K_1:K_{k+1}]
		&=[\Rist_{H_d}(1):K_k\cap\Rist_{H_d}(1)]\\
		&=[K_k\Rist_{H_d}(1):K_k].
	\end{aligned}
	\]
	Since $K_k\Rist_{H_d}(1)\leq H_d$, it follows that $[K_1:K_{k+1}]$ divides $[H_d:K_k]$. Consequently, $[H_d:K_{k+1}]$ divides $[H_d:K_1][H_d:K_k]$ and hence, by the induction hypothesis,
	\[
	[H_d:K_{k+1}]\mid[H_d:K_1]^{k+1}.
	\]
	This proves Equation~\eqref{eq:levelindex}.
	
	Since $\Rist_{H_d}(\wh{k})= \prod_{v\in X^k}\Rist_{H_d}(v)$ and $\pi_v(\Rist_{H_d}(v))=K_k$ for every $v\in X^k$, we have $\psi_k(\Rist_{H_d}(\wh{k}))=K_k^{d^k}$. Consequently, the quotient $\St_{H_d}(\wh{k})/\Rist_{H_d}(\wh{k})$ embeds into $(H_d/K_k)^{d^k}$.
	By Proposition~\ref{prop:index} and Equation~\eqref{eq:levelindex}, $K_k$ has finite index in $H_d$. Thus $[\St_{H_d}(\wh{k}):\Rist_{H_d}(\wh{k})]<\infty$. Since $[H_d:\St_{H_d}(\wh{k})]<\infty$, we have $[H_d:\Rist_{H_d}(\wh{k})]<\infty$ for every
	$k\geq1$. Therefore, $H_d$ is branch. By \cite[Theorem~1.1]{GS06}, $H_d$ is non-contracting for $d\geq4$.
	
	Finally, for $d=4$, by Proposition~\ref{prop:index} and Equation~\eqref{eq:levelindex}, we have $[H_4:K_k]\mid 2^{18k}$. Since the quotient $\St_{H_4}(\wh{k})/\Rist_{H_4}(\wh{k})$ embeds into $(H_4/K_k)^{4^k}$, it is a finite $2$-group for every $k\geq1$. Therefore, the rigid kernel of $H_4$ is a pro-$2$ group.
\end{proof}

\section*{Acknowledgements}
The author is supported by the National Postdoctoral Fellowship of the Anusandhan National Research Foundation (ANRF), Government of India, under File No. PDF/2026/004909.

\section*{AI Disclosure}
The author initially investigated the rigid stabilizers of the Hanoi Towers groups, with particular emphasis on $H_4$. During this investigation, OpenAI's ChatGPT was used to assist in obtaining certain elements with prescribed sections and exploring commutator constructions. These calculations provided insight into possible approaches to establishing the branchness of $H_d$ for all $d\geq4$. ChatGPT was also used in revising certain proofs and improving the exposition of the paper.

\end{document}